\documentclass[10pt]{article}

\usepackage[T1]{fontenc}
\usepackage[utf8]{inputenc}
\usepackage{lmodern}

\usepackage{amsmath,amsfonts,mathtools}
\usepackage{amssymb,amsthm}
\usepackage{bm}

\usepackage{booktabs}
\usepackage{tabularx}
\usepackage{array}
\usepackage{geometry}
\usepackage{graphicx}
\usepackage{longtable}
\usepackage{multirow}
\usepackage{indentfirst}
\usepackage{enumitem}
\usepackage{xcolor}
\usepackage{hyperref}
\usepackage{bookmark}
\usepackage{needspace}
\hypersetup{
	colorlinks=true,
	linkcolor=blue!45!black,
	citecolor=blue!45!black,
	urlcolor=blue!45!black,
	pdftitle={Quasi-orthogonal bases of six-dimensional lattices}
}

\setlist[enumerate]{
	label=(\roman*),
	leftmargin=*,
	itemsep=3pt
}

\newtheorem{theorem}{Theorem}
\newtheorem{lemma}{Lemma}
\newtheorem{proposition}{Proposition}

\theoremstyle{definition}

\theoremstyle{remark}
\newtheorem{remark}{Remark}

\begin{document}

\baselineskip 17pt
\title{A sharp bound for quasi-orthogonal bases of six-dimensional lattices}

\author{
	Pengjie Zhong\textsuperscript{1}
	and Jinquan Luo\textsuperscript{2}
}

\date{}

\maketitle

\begingroup
\renewcommand{\thefootnote}{}
\footnotetext{

	The authors are with the School of Mathematics and Statistics \& Hubei Key Laboratory of Mathematical Sciences, Central China Normal University, Wuhan 430079, China.

	\textit{Email:} luojinquan@mail.ccnu.edu.cn(Jinquan Luo).

	\textit{Email:} pengjiezhong.math@qq.com(Pengjie Zhong).
}
\endgroup
\quad

\begin{abstract}
We study the universal quasi-orthogonality constant
\(\beta_n\), which gives the sharp universal bound
for the quasi-orthogonal basis problem (QOBP). The QOBP is a fundamental problem in lattice basis reduction
and is closely related to lattice-based cryptography. We prove that \(\beta_6=\frac{\sqrt3}{8}\) and that this bound
is attained by the root lattice \(E_6\). More strongly, we show that any primitive tuple of at most five shortest vectors in a six-dimensional lattice can be extended to a basis satisfying the sharp quasi-orthogonality bound. Our proof combines finite-index analysis, geometric inequalities, deformations of Gram matrices, and descending induction on the dimension of the span of shortest vectors.
\end{abstract}


\section{Introduction}
\label{sec:intro}

Finding short and nearly orthogonal lattice bases is a fundamental
problem in the geometry of numbers and lattice reduction.
The development of lattice reduction algorithms, particularly
the Lenstra--Lenstra--Lov\'asz (LLL) algorithm, has led to
important applications in polynomial factorization and
the nearest lattice point problem~\cite{Babai1986,Lenstra1982}.
The quasi-orthogonal basis problem (QOBP) seeks a basis that
minimizes the product of its vector lengths~\cite{Zong2026}.
Nearly orthogonal lattice bases are important in lattice-based
cryptography~\cite{Zong2025}, particularly in the GGH
cryptosystem~\cite{Zong2026}, and have applications in signal
detection and precoding in wireless
communications~\cite{Wuebben2011}.
These applications highlight the theoretical and
computational significance of the QOBP.
The QOBP is closely related to the orthogonality defect,
which measures the deviation of a lattice basis from
orthogonality. The constant \(\beta_n\) studied in this paper provides a sharp
universal bound for the QOBP in dimension \(n\) and serves as
a theoretical benchmark for finding optimal lattice bases.

The study of \(\beta_n\) is closely related to classical
reduction theory, particularly the comparison between
lattice bases and successive minima.
Lagarias, Lenstra and Schnorr established bounds on the lengths
of Korkin--Zolotarev reduced basis vectors in terms of
successive minima~\cite{LagariasLenstraSchnorr1990}.
These bounds also provide lower bounds for \(\beta_n\).
A fundamental difficulty is that vectors attaining the
successive minima may generate a proper sublattice rather
than the full lattice.
Davenport and Watson~\cite{DavenportWatson1954} studied
the indices associated with such vectors.
Van der Waerden~\cite{vanderWaerden1956} investigated
the relationship between successive minima and reduced bases,
while Watson~\cite{Watson1971} further studied determinants
of sets of linearly independent shortest vectors.
Conway and Sloane~\cite{ConwaySloane1995} later constructed
lattices generated by their shortest vectors but admitting
no basis of shortest vectors.
Martinet obtained important estimates relating lattice bases
to successive minima~\cite{Martinet2014}, while Blichfeldt
made fundamental contributions to the study of Hermite
constants~\cite{Blichfeldt1935}.
These results provide useful bounds for the study of
\(\beta_n\).

Hermite's classical reduction theory provides a general
lower bound for \(\beta_n\)~\cite{Hermite1850}.
Van der Waerden~\cite{vanderWaerden1956} surveyed
classical lower bounds relevant to \(\beta_n\).
Later, Lagarias et al.~\cite{LagariasLenstraSchnorr1990}
established bounds for Korkin--Zolotarev reduced bases.
More recently, Porter et al.~\cite{PorterDableHeathLing2024}
improved orthogonality-defect bounds for
Hermite--Korkin--Zolotarev reduced bases.
Zong~\cite{Zong2026} subsequently reviewed the known results
and highlighted the determination of \(\beta_n\) as an
important problem.
Prior to this work, the exact values of \(\beta_n\) were known
only for \(n\le5\).
Lagrange established the binary reduction theory
\cite{Lagrange1773}, yielding
\(\beta_2=\frac{\sqrt3}{2}\).
Mahler obtained sharp ternary and quaternary inequalities
\cite{Mahler1940,Mahler1946}, which give
\(\beta_3=\frac{\sqrt2}{2}\) and \(\beta_4=\frac12\).
The five-dimensional results of van der Waerden and Nelson
\cite{Nelson1974,vanderWaerden1969} yield
\(\beta_5=\frac{\sqrt2}{4}\).
Thus dimension six was the first unresolved case.
In this paper, we determine \(\beta_6\) and prove a stronger
basis-extension result for primitive tuples of shortest vectors.

The paper is organized as follows.
Section~\ref{sec:prelim} introduces the notation and preliminary results.
In Section~\ref{sec:finite-index}, we analyze finite-index extensions
of sublattices generated by successive-minimum frames and prove
the basis-extension result.
Finally, Section~\ref{sec:proof} uses this result to establish
\(\beta_6=\frac{\sqrt3}{8}\).

\section{Preliminaries}
\label{sec:prelim}

We use the Euclidean inner product \(\langle \cdot,\cdot\rangle\) and norm
\(\lVert \cdot\rVert\). Throughout this paper, we consider only full-rank
lattices. A lattice in \(\mathbb R^n\) is a set
\(\Lambda=\sum_{i=1}^n\mathbb Z\bm b_i\),
where \(B=(\bm b_1,\ldots,\bm b_n)\) is a linearly
independent tuple called a basis of \(\Lambda\).
The Gram matrix of \(B\) and the covolume of \(\Lambda\) are given by
\[
G_B=(\langle \bm b_i,\bm b_j\rangle)_{1\le i,j\le n},
\quad
\det(\Lambda)=\sqrt{\det G_B}
=
\left|\det(\bm b_1,\ldots,\bm b_n)\right|.
\]
\textbf{The Quasi-Orthogonal Basis Problem (QOBP).}
Given an \(n\)-dimensional lattice \(\Lambda\), find a basis
\(\{\bm b_1,\ldots,\bm b_n\}\) to minimize
\(
\prod_{i=1}^n \lVert \bm b_i\rVert.
\)

For \(n\ge1\), let \(\beta_n\) denote the largest constant
such that every  lattice \(\Lambda\subset\mathbb R^n\)
admits a basis \(B=(\bm b_1,\ldots,\bm b_n)\) satisfying
\begin{equation}
	\label{eq:beta}
	\frac{\det(\Lambda)}
	{\prod_{i=1}^n\lVert \bm b_i\rVert}
	\ge\beta_n.
\end{equation}
Equivalently,
\begin{equation}
	\label{eq:beta-definition}
	\beta_n
	=\min_{\substack{\Lambda\subset\mathbb R^n}}
	\max_{B\text{ basis of }\Lambda}
	\frac{\det(\Lambda)}
	{\prod_{i=1}^n\lVert\bm b_i\rVert}.
\end{equation}
We call \(\beta_n\) the universal quasi-orthogonality constant.
Then determining \(\beta_n\) yields the sharp universal bound
for the QOBP in dimension \(n\).

By Hadamard's inequality~\cite[p.~135]{Lenstra2008}, we have
\begin{equation}
	\label{eq:had}
	\det(\Lambda)^2
	\le\prod_{i=1}^n\lVert \bm b_i\rVert^2.
\end{equation}
If \(\Gamma\subseteq\Lambda\) is a sublattice of rank \(n\), then
\[
\det(\Gamma)=[\Lambda:\Gamma]\det(\Lambda).
\]
Let \(E=(\bm e_1,\ldots,\bm e_n)\) and
\(B=(\bm v_1,\ldots,\bm v_n)\) be bases of
the lattices \(\Lambda_E\) and \(\Lambda_B\), respectively.
Writing \(B=EA\) with \(A\in\mathbb R^{n\times n}\),
define \(\det\nolimits_E(B)=\det A.\)
Then
\(\det(\Lambda_B)=|\det\nolimits_E(B)|\det(\Lambda_E)\).
If \(\Lambda_E\subseteq\Lambda\) and \(B\subseteq\Lambda\),
then \(B\) is a basis of \(\Lambda\) if and only if
\[
|\det\nolimits_E(B)|=[\Lambda:\Lambda_E]^{-1}.
\]

For \(1\le i\le n\), the \(i\)-th successive minimum of \(\Lambda\) is
\[
\lambda_i(\Lambda)
=
\min\left\{
\rho>0:
\dim\operatorname{span}_{\mathbb R}\{\bm x\in\Lambda:\lVert \bm x\rVert\le\rho\}\ge i
\right\}.
\]
Thus
\[
0<\lambda_1(\Lambda)\le\cdots\le\lambda_n(\Lambda),
\quad
\lambda_1(\Lambda)
=\min_{\bm 0\ne\bm v\in\Lambda}\lVert \bm v\rVert.
\]
A \emph{successive-minimum frame} is a linearly independent tuple
\(E=(\bm e_1,\ldots,\bm e_n)\subset\Lambda\) such that, after
ordering, \(\lVert \bm e_i\rVert=\lambda_i(\Lambda)\).

\begin{lemma}
	\label{lem:sm}
	Let \(E=(\bm e_1,\ldots,\bm e_n)\) be a
	successive-minimum frame. For every
	\(\bm x=\sum_{i=1}^n x_i\bm e_i
	\in\Lambda\setminus\{\bm0\}\), where \(x_i\in\mathbb R\),
	\begin{equation}
		\label{eq:sm}
		\lVert \bm x\rVert^2
		\ge
		\max\{\lVert \bm e_i\rVert^2:x_i\ne0\}.
	\end{equation}
	In particular,
	\begin{equation}
		\label{eq:pair}
		2|\langle\bm e_i,\bm e_j\rangle|
		\le
		\min\{\lVert \bm e_i\rVert^2,\lVert \bm e_j\rVert^2\}
		\quad(i\ne j).
	\end{equation}
\end{lemma}

\begin{proof}
We may assume
\(\lVert\bm e_i\rVert=\lambda_i(\Lambda)\)
for \(1\le i\le n\).	
	Put \(A=\max_{x_i\ne0}\lVert \bm e_i\rVert^2\)
and let \(j\) be the smallest index such that
\(\lVert \bm e_j\rVert^2=A\).
Then \(\lVert \bm e_i\rVert^2<A\) for \(i<j\).
Since \(\bm x=\sum_i x_i\bm e_i\) with \(x_i\ne0\) for some \(i\ge j\),
the vectors \(\bm e_1,\ldots,\bm e_{j-1},\bm x\)
are linearly independent.

If \(\lVert \bm x\rVert^2<A\), these would be
\(j\) linearly independent lattice vectors
of length strictly less than
\(\lambda_j(\Lambda)=\sqrt A\),
contradicting the definition of successive minima.
Hence \(\lVert \bm x\rVert^2\ge A\).
	
Applying \eqref{eq:sm} to \(\bm e_i\pm\bm e_j\), we obtain
	\[
	\lVert \bm e_i\rVert^2+\lVert \bm e_j\rVert^2\pm	2\langle\bm e_i,\bm e_j\rangle
	\ge
	\max\{\lVert \bm e_i\rVert^2,\lVert \bm e_j\rVert^2\},
	\]
	which yields \eqref{eq:pair}.
\end{proof}

Define the normalized successive-minimum product and the Hermite constant by
\begin{equation}
	\label{eq:Mlamu}
	M(\Lambda)
	=
	\frac{\prod_{i=1}^n\lambda_i(\Lambda)^2}
	{\det(\Lambda)^2},
	\qquad
	\gamma_n
	=
	\sup_{\Lambda\subset\mathbb R^n}
	\frac{\lambda_1(\Lambda)^2}
	{\det(\Lambda)^{2/n}}.
\end{equation}

\begin{lemma}[{\cite[Theorem~2.6.8]{Martinet2003}}]
	\label{lem:martinet-comparison}
	For every  lattice \(\Lambda\subset\mathbb R^n\), we have
	\(
	M(\Lambda)\le\gamma_n^n.
	\)
\end{lemma}

A linearly independent tuple
\(P=(\bm p_1,\ldots,\bm p_k)\subset\Lambda\) is
\emph{primitive} if
\begin{equation}
	\label{eq:primitive}
	\Lambda\cap\operatorname{span}_{\mathbb R} P=\sum_{i=1}^k\mathbb Z\bm p_i.
\end{equation}
Equivalently, \(P\) extends to a basis of \(\Lambda\).
The empty tuple is primitive.

A basis \(B=(\bm b_1,\ldots,\bm b_m)\) of \(\Lambda\)
is \emph{Minkowski reduced} if, for each \(i\), \(\bm b_i\)
has minimum length among all \(\bm x\in\Lambda\) for which
\((\bm b_1,\ldots,\bm b_{i-1},\bm x)\) is primitive.

\begin{lemma}[{\cite[p.~46, (1.1)--(1.2)]{Barnes1978}}]
	\label{lem:reduced-five}
	If \((\bm b_1,\ldots,\bm b_5)\) is a Minkowski-reduced basis
	of a five-dimensional lattice \(\Gamma\), then
	\[
	\prod_{i=1}^5\lVert \bm b_i\rVert^2
	\le8\det(\Gamma)^2.
	\]
\end{lemma}

Let \(\operatorname{Sym}_m(\mathbb R)\) denote the space of real
symmetric \(m\times m\) matrices. For
\(H\in\operatorname{Sym}_m(\mathbb R)\), write \(H\succ0\) if
\(\bm x^{\mathsf T}H\bm x>0\) for every
\(\bm0\ne\bm x\in\mathbb R^m\).
For a square matrix \(A=(a_{ij})\), define
\(\operatorname{tr}(A)=\sum_i a_{ii}\).
Let \(I_m\) denote the \(m\times m\) identity matrix, and put
\(\bm1_m=(1,\ldots,1)^{\mathsf T}\).
For a vector \(\bm c=(c_1,\ldots,c_m)\), write
\(\operatorname{supp}(\bm c)=\{i:c_i\ne0\}\) and
\(\operatorname{wt}(\bm c)=|\operatorname{supp}(\bm c)|\).
Finally, let \(\mathbb F_2\) denote the field with two elements.

\section{Finite-index extensions}
\label{sec:finite-index}
Let \(\Lambda\subset\mathbb R^6\) be a  lattice and let
\(E=(\bm e_1,\ldots,\bm e_6)\) be a successive-minimum frame
with Gram matrix \(G_E\). Put
\(\Lambda'=\sum_{i=1}^6\mathbb Z\bm e_i\).
Since \(E\) is a basis of \(\Lambda'\), we have by \eqref{eq:had}
\[
\det(\Lambda')^2
\le
\prod_{i=1}^6\lVert \bm e_i\rVert^2
=
\prod_{i=1}^6\lambda_i(\Lambda)^2.
\]
Using \(\det(\Lambda')=[\Lambda:\Lambda']\det(\Lambda)\), we obtain
\([\Lambda:\Lambda']^2\le M(\Lambda)\), where \( M(\Lambda)\)  is defined in \eqref{eq:Mlamu}.
Combining this with Lemma~\ref{lem:martinet-comparison} and
\(\gamma_6^6=\frac{64}{3}\)~\cite[p.~235]{Barnes19571}, we deduce
\begin{equation}
	\label{eq:index}
	[\Lambda:\Lambda']^2\le M(\Lambda)\le\frac{64}{3}.
\end{equation}
Since \([\Lambda:\Lambda']\) is a positive integer, we have
\begin{equation}
	\label{eq:index1t4}
	[\Lambda:\Lambda']\in\{1,2,3,4\}
\end{equation}

	If \([\Lambda:\Lambda']=1\), then \(B=E\) is a basis of
\(\Lambda\). By \eqref{eq:index}, we have
\[
\frac{\det(\Lambda)}{\prod_{i=1}^6\lVert\bm e_i\rVert}
=\frac{1}{\sqrt{M(\Lambda)}}\ge\frac{\sqrt3}{8}.
\]
We use the following form of Watson's identity
\cite[Proposition~5.1]{KellerMartinetSchurmann2012}.

\begin{lemma}
	\label{lem:watson-identity}
	Let \(E=(\bm e_1,\ldots,\bm e_n)\) be linearly independent.
	Let \(\varnothing\ne S\subseteq\{1,\ldots,n\}\) and let
	\(m\ge2\) be an integer. If
	\(\bm h=\frac1m\sum_{i\in S}\bm e_i\), then
	\begin{equation}
		\label{eq:watson}
		\sum_{i\in S}
		\bigl(
		\lVert\bm h-\bm e_i\rVert^2
		-\lVert\bm e_i\rVert^2
		\bigr)
		=
		(|S|-2m)\lVert\bm h\rVert^2.
	\end{equation}
\end{lemma}

Combining Lemma~\ref{lem:watson-identity} with
Lemma~\ref{lem:sm}, we have the following consequence.

\begin{lemma}
	\label{lem:watson}
	Let \(E=(\bm e_1,\ldots,\bm e_n)\subset\Lambda\) be a
	successive-minimum frame. Let
	\(\varnothing\ne S\subseteq\{1,\ldots,n\}\) and let
	\(m\ge2\) be an integer. Suppose
	\(\bm h=\frac1m\sum_{i\in S}\bm e_i\in\Lambda\).
	Then the following hold:
	\begin{enumerate}
		\item[(i)] \(|S|\ge2m\).
		
		\item[(ii)] If \(|S|=2m\), then the vectors
		\(\bm e_i\), \(i\in S\), all have the same length and
		\(\lVert\bm h-\bm e_i\rVert=\lVert\bm e_i\rVert\)
		for every \(i\in S\).
	\end{enumerate}
\end{lemma}

\begin{proof}
	Put \(A=\max_{i\in S}\lVert\bm e_i\rVert^2\).
	By Lemma~\ref{lem:sm},
	\(\lVert\bm h-\bm e_i\rVert^2\ge A\) for every \(i\in S\).
	Hence every term on the left-hand side of \eqref{eq:watson}
	is nonnegative, which implies 
	\(|S|\ge2m\).
	If \(|S|=2m\), then 
	\[
	|S|A
	\le
	\sum_{i\in S}\lVert\bm h-\bm e_i\rVert^2
	=
	\sum_{i\in S}\lVert\bm e_i\rVert^2
	\le
	|S|A.
	\]
Hence equality holds in both inequalities and therefore
\(\lVert\bm e_i\rVert^2=A\) and
\(\lVert\bm h-\bm e_i\rVert^2=A\) for every \(i\in S\),
which proves (ii).
\end{proof}

For \([\Lambda:\Lambda']=2\), let \(\bm h+\Lambda'\) be the nonzero coset
of \(\Lambda/\Lambda'\). Then \(2\bm h\in\Lambda'\).
Set
\(
2\bm h=\sum_{i=1}^6 a_i\bm e_i,
a_i\in\mathbb Z.
\)
Replacing \(\bm h\) by \(\bm h+\bm y\) for a suitable
\(\bm y\in\Lambda'\), we may reduce each \(a_i\) modulo \(2\).
 Hence, with
\(S=\{i:a_i=1\}\), we may assume
\begin{equation}
	\label{eq:index-two-coset}
	\bm h=\frac12\sum_{i\in S}\bm e_i,
	\qquad
	\Lambda=\Lambda'+\mathbb Z\bm h,
\end{equation}
where \(\varnothing\ne S\subseteq\{1,\ldots,6\}\).
By Lemma~\ref{lem:watson}~(i), we have
\(|S|\ge4\), which implies \(|S|\in\{4,5,6\}\).
\subsection{Case \texorpdfstring{\([\Lambda:\Lambda']=2\), \(|S|=4\)}{iota=2, |S|=4}}

In this subsection, we consider the case where
\([\Lambda:\Lambda']=2\) and \(|S|=4\).
We show that for any \(i\in S\), we may replace \(\bm e_i\)
by \(\bm h\) to obtain a basis \(B\) of \(\Lambda\) satisfying
\[
\frac{\det(\Lambda)}
{\prod_{\bm b\in B}\lVert\bm b\rVert}
\ge\frac{\sqrt3}{8}.
\]

\begin{lemma}
	\label{lem:index-two-support-four}
	Assume that \([\Lambda:\Lambda']=2\) and \(|S|=4\) and set
	\(
	A=\max_{i\in S}\lVert \bm e_i\rVert^2.
	\)
	Then the following hold:
	\begin{enumerate}
		\item[(i)] \(\lVert \bm e_i\rVert^2=A\) for all \(i\in S\).

		\item[(ii)] For every
		\(\bm\varepsilon=(\varepsilon_i)_{i\in S}\in\{\pm1\}^S\), the vector
		\(
		\bm v_{\bm\varepsilon}
		=
		\frac12\sum_{i\in S}\varepsilon_i\bm e_i
		\)
		satisfies \(\lVert \bm v_{\bm\varepsilon}\rVert^2=A\).
	Moreover, for every \(j\in S\), 
	\(
	(\bm e_1,\ldots,\bm e_{j-1},
	\bm v_{\bm\varepsilon},
	\bm e_{j+1},\ldots,\bm e_6)
\)
	is a basis of \(\Lambda\).
	\end{enumerate}
\end{lemma}

\begin{proof}
	Since
	\[
	\bm v_{\bm\varepsilon}
	=
	\frac12\sum_{i\in S}\bm e_i-\sum_{\substack{i\in S\\ \varepsilon_i=-1}}\bm e_i
	\in\Lambda,
	\]
	we deduce from Lemma~\ref{lem:sm} that
	\(\lVert \bm v_{\bm\varepsilon}\rVert^2\ge A\) for every
	\(\bm\varepsilon\in\{\pm1\}^S\). Averaging over all
	\(\bm\varepsilon\in\{\pm1\}^S\), we obtain
	\[
	A
	\le
	2^{-4}\sum_{\bm\varepsilon\in\{\pm1\}^S}
	\lVert \bm v_{\bm\varepsilon}\rVert^2
	=
	\frac14\sum_{i\in S}\lVert \bm e_i\rVert^2
	\le A.
	\]
Therefore
	\(\lVert \bm e_i\rVert^2=A\) for all \(i\in S\) and
	\(\lVert \bm v_{\bm\varepsilon}\rVert^2=A\) for every
	\(\bm\varepsilon\in\{\pm1\}^S\).

Finally, for any \(j\in S\), let
\(B=(\bm e_1,\ldots,\bm e_{j-1},\bm v_{\bm\varepsilon},
\bm e_{j+1},\ldots,\bm e_6)\). 
Since \(B\subseteq\Lambda\) and
\[
|\det\nolimits_E(B)|=\frac12=[\Lambda:\Lambda']^{-1},
\]
the tuple \(B\) is a basis of \(\Lambda\).
\end{proof}

\begin{proposition}
	\label{prop:index-two-support-four-bound}
	Assume \([\Lambda:\Lambda']=2\) and \(|S|=4\). Any primitive tuple \(P\) of at most five shortest vectors in \(E\)
	extends to a basis \(B\) of \(\Lambda\) satisfying
	\[
\frac{\det(\Lambda)}
{\prod_{\bm b\in B}\lVert\bm b\rVert}
	\ge\frac{\sqrt3}{8}.
	\]
\end{proposition}

\begin{proof}
	Write \(P=(\bm e_i)_{i\in I}\), where
	\(I\subseteq\{1,\ldots,6\}\). By \eqref{eq:primitive},
	\[
	\Lambda\cap\operatorname{span}_{\mathbb R}P
	=
	\sum_{i\in I}\mathbb Z\bm e_i.
	\]
	If \(S\subseteq I\), then by \eqref{eq:index-two-coset},
	\[
	\bm h=\frac12\sum_{i\in S}\bm e_i
	\in
	\left(
	\Lambda\cap\operatorname{span}_{\mathbb R}P
	\right)
	\setminus
	\sum_{i\in I}\mathbb Z\bm e_i,
	\]
	a contradiction. Hence \(S\setminus I\ne\varnothing\).
	
	Choose \(j\in S\setminus I\) and put
	\(
	B=(\bm e_1,\ldots,\bm e_{j-1},
	\bm h,\bm e_{j+1},\ldots,\bm e_6).
	\)
	Then \(B\) contains \(P\). By
	Lemma~\ref{lem:index-two-support-four},
	\(B\) is a basis of \(\Lambda\) and
	\(\lVert\bm h\rVert=\lVert\bm e_j\rVert\).
	Hence
	\(\prod_{\bm b\in B}\lVert\bm b\rVert
	=\prod_{i=1}^6\lambda_i(\Lambda)\), and \eqref{eq:index} gives
	\[
	\frac{\det(\Lambda)}
	{\prod_{\bm b\in B}\lVert\bm b\rVert}
	=
	\frac1{\sqrt{M(\Lambda)}}
	\ge\frac{\sqrt3}{8}.
	\]
\end{proof}

\subsection{Case \texorpdfstring{\([\Lambda:\Lambda']=2\), \(|S|=5\)}{iota=2, |S|=5}}
\label{sec:s5}

In this subsection, we consider the case where
\([\Lambda:\Lambda']=2\), \(|S|=5\) and  \(\max_{i\in S}\lVert\bm e_i\rVert^2
\le\lVert\bm e_k\rVert^2, k \notin S\); the remaining case are treated  in Section~\ref{subsecbuchong}.
We may assume \(S=\{1,\ldots,5\}\). Then
\(\max_{i\in S}\lVert\bm e_i\rVert^2
\le\lVert\bm e_6\rVert^2\) and
\begin{equation}
	\label{eq:s5-lattice}
	\Lambda=\sum_{i=1}^6\mathbb Z\bm e_i+\mathbb Z\bm h,
	\qquad
	\bm h=\frac12\sum_{i=1}^5\bm e_i.
\end{equation}

By Lemma~\ref{lem:reduced-five} and the covering estimate
\eqref{eq:cover-five} applied to the orthogonal projection of
\(\bm e_6\) onto \(\operatorname{span}_{\mathbb R}(\bm e_1,\ldots,\bm e_5)\),
we can replace \(\bm e_j\) by a vector \(\bm f\) to obtain
a basis \(B\) of \(\Lambda\) satisfying
\[
\frac{\det(\Lambda)}
{\prod_{\bm b\in B}\lVert\bm b\rVert}
\ge\frac{\sqrt3}{8}.
\]
\begin{lemma}
	\label{lem:cover-five}
	Let \(\bm u_1,\ldots,\bm u_5\) be linearly independent and put
	\(L=\sum_{i=1}^5\mathbb Z\bm u_i+\mathbb Z\bm d\), where
	\(\bm d=\frac12\sum_{i=1}^5\bm u_i\).
	For every \(\bm x\in\operatorname{span}_{\mathbb R} L\),
	\begin{equation}
		\label{eq:cover-five}
		\min_{\bm y\in L}\lVert \bm x-\bm y\rVert^2
		\le\frac18\sum_{i=1}^5\lVert \bm u_i\rVert^2.
	\end{equation}
\end{lemma}

\begin{proof}
After translating \(\bm x\) by an element of
\(\sum_i\mathbb Z\bm u_i\), we may write
\(\bm x=\sum_i s_i\bm u_i\) with \(|s_i|\le\frac{1}{2}\).
For any \(\varepsilon_i\in\{\pm1\}\), replace
\(\bm u_i\) by \(\varepsilon_i\bm u_i\). Redefine \(\bm d=\frac12\sum_{i=1}^5\bm u_i\);
this does not change \(L\).
Choose
\[
\varepsilon_i=
\begin{cases}
	1, & s_i\ge0,\\
	-1, & s_i<0,
\end{cases}
\]
so that \(s_i\bm u_i=|s_i|(\varepsilon_i\bm u_i)\).
Denoting \(\varepsilon_i\bm u_i\) again by \(\bm u_i\), we may assume
\(\bm x=\sum_i t_i\bm u_i\) with \(t_i=|s_i|\in[0,\frac{1}{2}]\).

	Choose \(p\) such that
	\[
	\max\left\{\frac12-\min_i t_i,\,
	1-\sum_i t_i\right\}
	\le p\le
	\min\left\{1-\max_i t_i,\,
	\frac52-\sum_i t_i\right\}.
	\]
	Such a \(p\) exists since
	\(\max_i t_i-\min_i t_i\le\frac{1}{2}\),
	\(\sum_i t_i\ge\max_i t_i\), and
	\(\sum_i t_i-\min_i t_i\le2\).
	Define
	\[
	\begin{aligned}
		\alpha_i&=\frac{p+t_i-\frac{1}{2}}{4},
		&
		\eta_i&=\frac{1-p-t_i}{4}
		\qquad(1\le i\le5),\\
		\alpha_0&=\frac{\frac{5}{2}-p-\sum_i t_i}{4},
		&
		\eta_0&=\frac{p+\sum_i t_i-1}{4}.
	\end{aligned}
	\]
	These weights are nonnegative and satisfy
	\(\alpha_0+\eta_0+\sum_i(\alpha_i+\eta_i)=1\).
	Expanding the squared norms, we have
	\begin{equation}
		\label{eq:cover-identity}
		\alpha_0\lVert \bm x\rVert^2
			+\sum_{i=1}^5\alpha_i\lVert \bm x-\bm u_i\rVert^2
			+\eta_0\lVert \bm x-\bm d\rVert^2
		+\sum_{i=1}^5\eta_i
			\lVert \bm x-\bm d+\bm u_i\rVert^2
			=\frac18\sum_{i=1}^5\lVert \bm u_i\rVert^2.
	\end{equation}
	Since \(\bm0,\bm u_i,\bm d,\bm d-\bm u_i\in L\)
	and the nonnegative weights sum to \(1\),
	the left-hand side of \eqref{eq:cover-identity}
	is at least
	\(\min_{\bm y\in L}\lVert \bm x-\bm y\rVert^2\).
\end{proof}

Put \(\Lambda_0=\sum_{i=1}^5\mathbb Z\bm e_i+\mathbb Z\bm h\) and
\(A=\max_{1\le i\le5}\lVert\bm e_i\rVert^2\).
Write the Gram matrix of \(E\) as
\begin{equation}
	\label{eq:s5-block}
	G_E=
	\begin{pmatrix}
		H&\bm g\\
		\bm g^{\mathsf T}&\lVert \bm e_6\rVert^2
	\end{pmatrix},
\end{equation}
where \(H=(\langle\bm e_i,\bm e_j\rangle)_{1\le i,j\le5}\) and
\(\bm g=(\langle\bm e_i,\bm e_6\rangle)_{1\le i\le5}\).
Put \(\delta=\lVert\bm e_6\rVert^2-\bm g^{\mathsf T}H^{-1}\bm g\).
Since \([\Lambda:\Lambda']=2\) and
\(\left[\Lambda_0:\sum_{i=1}^5\mathbb Z\bm e_i\right]=2\), we have
\[
\det(\Lambda_0)^2
=\frac14\det H,
\qquad
\det(\Lambda)^2
=\frac14\det G_E.
\]
Moreover, by \eqref{eq:s5-block},
\(
\det G_E
=
\delta\det H.
\)
Hence
\begin{equation}
	\label{eq:s5-volume}
	\det(\Lambda)^2
	=
	\delta\det(\Lambda_0)^2.
\end{equation}

\begin{proposition}
	\label{prop:s5}
	For the lattice \(\Lambda\) in \eqref{eq:s5-lattice}, assume
	\(A\le\lVert \bm e_6\rVert^2\). Let \(j\in S\) satisfy
	\(\lVert \bm e_j\rVert^2=A\). Then the following hold:
	\begin{enumerate}
		\item[(i)] There exists \(\bm f\in\Lambda_0\) such that
		\(
		B
		=(\bm e_1,\ldots,\bm e_{j-1},\bm f,
		\bm e_{j+1},\ldots,\bm e_6)
		\)
		is a basis of \(\Lambda\) satisfying
		\[
	\frac{\det(\Lambda)}
	{\prod_{\bm b\in B}\lVert\bm b\rVert}
		\ge\frac{\sqrt3}{8}.
		\]
		
		If \(\lVert\bm e_i\rVert^2=A\) for all \(i\in S\),
		then \(\bm f\) may be chosen as
		\(\bm f=\frac12\sum_{i\in S}\varepsilon_i\bm e_i\),
		where \(\varepsilon_i\in\{\pm1\}\).
		
		\item[(ii)] If \(P\) is a primitive subtuple of shortest vectors
		from \(E\), then \(j\) may be chosen so that
		\(\bm e_j\notin P\), and hence \(B\) contains \(P\).
	\end{enumerate}
\end{proposition}

\begin{proof}
	For (i), after relabeling, assume \(j=5\) and
	\(\lVert \bm e_1\rVert^2\le\cdots\le\lVert \bm e_5\rVert^2=A\).
	Put \(\Gamma=\sum_{i=1}^4\mathbb Z\bm e_i\) and choose
	\(\bm f\) of minimum length in \(\bm h+\Gamma\).
	Since \(\bm e_5=2\bm h-\sum_{i=1}^4\bm e_i\), we have
	\(\Lambda_0=\sum_{i=1}^5\mathbb Z\bm e_i+\mathbb Z\bm h=\Gamma+\mathbb Z\bm h=\Gamma+\mathbb Z\bm f\).
	Thus \(B_0=(\bm e_1,\ldots,\bm e_4,\bm f)\) is a basis of
	\(\Lambda_0\).
	
By \eqref{eq:sm}, every
\(\bm x\in\Lambda_0\setminus
\operatorname{span}_{\mathbb R}(\bm e_1,\ldots,\bm e_{i-1})\)
satisfies \(\lVert\bm x\rVert\ge\lVert\bm e_i\rVert\) for \(1\le i\le4\).
Since \(\Lambda_0/\Gamma\cong\mathbb Z\) is generated by
\(\bm h+\Gamma\), we have
\[
(\bm e_1,\ldots,\bm e_4,\bm x)
\text{ is a basis of }\Lambda_0
\iff
\bm x\in(\bm h+\Gamma)\cup(-\bm h+\Gamma).
\]
	These two cosets have the same minimum length,
which implies \(B_0\) is a Minkowski-reduced basis of \(\Lambda_0\). By
	Lemma~\ref{lem:reduced-five}, we obtain
\begin{equation}
	\label{eq:s5-b0}
	\prod_{\bm b\in B_0}\lVert\bm b\rVert^2
	=
	\prod_{i=1}^4\lVert\bm e_i\rVert^2
	\lVert\bm f\rVert^2
	\le
	8\det(\Lambda_0)^2.
\end{equation}
	
Write \(\bm e_6=\bm z+\bm w\), where
\(\bm z\in\operatorname{span}_{\mathbb R}\Lambda_0\) and
\(\bm w\perp\operatorname{span}_{\mathbb R}\Lambda_0\).
If \(\bm z=\sum_{i=1}^5c_i\bm e_i\), then \(H\bm c=\bm g\), where \(H\) and \(\bm g\) are defined in \eqref{eq:s5-block}.  Therefore
\(
\lVert\bm z\rVert^2
=
\bm c^{\mathsf T}H\bm c
=
\bm g^{\mathsf T}H^{-1}\bm g.
\)
Since \(\bm z\perp\bm w\),
\[
\lVert\bm w\rVert^2
=
\lVert\bm e_6\rVert^2-\lVert\bm z\rVert^2
=
\lVert\bm e_6\rVert^2-\bm g^{\mathsf T}H^{-1}\bm g
=
\delta,
\]
 where \(\delta\) is defined immediately after \eqref{eq:s5-block}.
For every \(\bm y\in\Lambda_0\), we have
\(\bm e_6-\bm y=(\bm z-\bm y)+\bm w\) with
\(\bm z-\bm y\perp\bm w\). Hence
\(
\lVert\bm e_6-\bm y\rVert^2
=
\lVert\bm z-\bm y\rVert^2+\delta.
\)
By Lemma \ref{lem:sm}, we have
\(\lVert\bm e_6-\bm y\rVert^2\ge\lVert\bm e_6\rVert^2\). Therefore
\[
\lVert\bm z-\bm y\rVert^2
=\lVert\bm e_6-\bm y\rVert^2-\delta
\ge\lVert\bm e_6\rVert^2-\delta
=\lVert\bm z\rVert^2.
\]
	Thus \(\bm0\) is a nearest point of \(\Lambda_0\) to \(\bm z\).
	Applying Lemma~\ref{lem:cover-five}, we conclude that
	\begin{equation}
		\label{eq:height}
		\delta
		=\lVert \bm e_6\rVert^2-\lVert \bm z\rVert^2
		\ge\lVert \bm e_6\rVert^2-\frac18\sum_{i=1}^5\lVert \bm e_i\rVert^2
		\ge\frac38\lVert \bm e_6\rVert^2.
	\end{equation}
	Since \(\Lambda=\Lambda_0+\mathbb Z\bm e_6\),
	\(B=(\bm e_1,\ldots,\bm e_4,\bm f,\bm e_6)\) is a basis of
	\(\Lambda\). By \eqref{eq:s5-volume}, \eqref{eq:s5-b0} and \eqref{eq:height},
	\[
	\frac{\det(\Lambda)^2}
	{\prod_{\bm b\in B}\lVert \bm b\rVert^2}
	=
	\frac{\det(\Lambda_0)^2}
	{\prod_{i=1}^4\lVert\bm e_i\rVert^2
		\lVert\bm f\rVert^2}
	\frac{\delta}{\lVert\bm e_6\rVert^2}
	\ge
	\frac{\delta}{8\lVert \bm e_6\rVert^2}
	\ge
	\frac{3}{64}.
	\]
	Taking square roots gives the required bound.
	
To complete (i), suppose that \(\lVert\bm e_i\rVert^2=A\)
for every \(i\in S\). Since \(\bm f\in\bm h+\Gamma\), write
\(\bm f=\frac12\sum_{i=1}^5a_i\bm e_i\), where each \(a_i\) is odd.
 For each \(i\), put \(B_i=(\bm e_1,\ldots,\bm e_{i-1},
\bm f,\bm e_{i+1},\ldots,\bm e_5)\) and let \(\Gamma_i\) be the lattice generated by \(B_i\).
Since \(\det_E(B_i)=a_i/2\) and
\([\Lambda_0:\sum_{j=1}^5\mathbb Z\bm e_j]=2\),
we obtain \([\Lambda_0:\Gamma_i]=|a_i|\), and hence
\(\det(\Gamma_i)=|a_i|\det(\Lambda_0)\).
By \eqref{eq:had} and \eqref{eq:s5-b0},
\[
a_i^2\det(\Lambda_0)^2
=\det(\Gamma_i)^2
\le A^4\lVert\bm f\rVert^2
\le 8\det(\Lambda_0)^2.
\]
Thus \(a_i^2\le8\). Since \(a_i\) is odd, \(a_i=\pm1\) for every \(i\).

	For (ii), since \(P\) is primitive, some \(j_0\in S\)
	satisfies \(\bm e_{j_0}\notin P\); otherwise \(\bm h\)
	would belong to \(\Lambda\cap\operatorname{span}_{\mathbb R}P\)
	but not to the integer span of \(P\).
	Since every vector in \(P\) is shortest, we may choose
	\(j\in S\) with \(\lVert\bm e_j\rVert^2=A\) and
	\(\bm e_j\notin P\).
	Applying (i) with this choice of \(j\), we obtain a basis
	\(B\) containing \(P\).
\end{proof}

\subsection{Case \texorpdfstring{\([\Lambda:\Lambda']=2\), \(|S|=6\)}{iota=2, |S|=6}}
\label{sec:k6}

In this subsection, we consider the case where \([\Lambda:\Lambda']=2\), \(|S|=5\) and all \(\bm e_i\) have the same length; the remaining cases are treated in Section~\ref{subsecbuchong}.
Thus we may write
\begin{equation}
	\label{eq:s6-lattice}
	\Lambda=\sum_{i=1}^6\mathbb Z\bm e_i+\mathbb Z\bm h,
	\quad
	\bm h=\frac12\sum_{i=1}^6\bm e_i,
	\quad
	\lVert \bm e_i\rVert=\lambda_1(\Lambda),
\end{equation}
where \(E=(\bm e_1,\ldots,\bm e_6)\) is a successive-minimum frame.

We deform the Gram matrix of \(E\) and use concavity to prove Proposition \ref{prop:k6}. We then  replace \(\bm e_j\) by a vector \(\bm h_{\bm s}=\frac12\sum_{i=1}^6s_i\bm e_i\)  to obtain a basis \(B\) of \(\Lambda\)
satisfying
\[
\frac{\det(\Lambda)}
{\prod_{\bm b\in B}\lVert\bm b\rVert}
\ge\frac{\sqrt3}{8}.
\]
\begin{lemma}
	\label{lem:concavity}
	For fixed \(\bm0\ne\bm v\in\mathbb R^m\), the function
	\[
	F_{\bm v}(M)
	=
	\log\det M-\log(\bm v^{\mathsf T}M\bm v)
	\]
	is concave on the set of positive definite symmetric matrices.
\end{lemma}

\begin{proof}
	For \(N\in\operatorname{Sym}_m(\mathbb R)\), put
	\(X=M^{-\frac{1}{2}}NM^{-\frac{1}{2}}\) and
	\(\bm u=M^{\frac{1}{2}}\bm v/\sqrt{\bm v^{\mathsf T}M\bm v}\).
	Then \(\lVert\bm u\rVert=1\), and
	\[
	(\bm u^{\mathsf T}X\bm u)^2
	\le\lVert X\bm u\rVert^2
	\le\operatorname{tr}(X^2).
	\]
	Therefore
	\[
	\left.
	\frac{d^2}{dt^2}F_{\bm v}(M+tN)
	\right|_{t=0}
	=
	-\operatorname{tr}(X^2)
	+(\bm u^{\mathsf T}X\bm u)^2
	\le0,
	\]
	which proves the assertion.
\end{proof}

\begin{lemma}	[{\cite[Section~6.2]{KellerMartinetSchurmann2012}}]
	\label{lem:no-cyclic-four}
	For a lattice \(\Lambda\subset\mathbb R^6\) , put
	\(
	\Lambda'=\sum_{i=1}^6\mathbb Z\bm e_i,
	\) where \(E=(\bm e_1,\ldots,\bm e_6)\) is a successive-minimum frame.
	If \([\Lambda:\Lambda']=4\), then \(\Lambda/\Lambda'\) is not cyclic
	.
\end{lemma}

\begin{lemma}
	\label{lem:k6-extra-shortest}
	For the lattice \(\Lambda\) in \eqref{eq:s6-lattice}, normalize
	\(\lambda_1(\Lambda)=1\). Let \(G\) be the Gram matrix of
	\(E\) and put \(v=\min_{\bm s\in\{-1,1\}^6}
	\left\lVert\frac12\sum_{i=1}^6s_i\bm e_i\right\rVert^2\),
	where \(\bm s=(s_1,\ldots,s_6)\).
	If \(v>1\) and \(\Lambda\) contains a shortest vector
	other than \(\pm\bm e_1,\ldots,\pm\bm e_6\), then
	\(|\langle \bm e_i,\bm e_j\rangle|=\frac{1}{2}\)
	for some \(1\le i<j\le6\).
\end{lemma}

\begin{proof}
	Recall that \(\Lambda'=\sum_{i=1}^6\mathbb Z\bm e_i\), and choose a
	shortest vector
	\(\bm x=\sum_{i=1}^6x_i\bm e_i\in
	\Lambda\setminus\{\pm\bm e_1,\ldots,\pm\bm e_6\}\).
	For each \(i\) with \(x_i\ne0\), the tuple
	\(
	(\bm e_1,\ldots,\bm e_{i-1},\bm x,
	\bm e_{i+1},\ldots,\bm e_6)
	\)
	is a successive-minimum frame of \(\Lambda\) and generates
	\(L_i=\mathbb Z\bm x+\sum_{j\ne i}\mathbb Z\bm e_j\).
	Applying the argument leading to \eqref{eq:index} to this frame gives
	\([\Lambda:L_i]\in\{1,2,3,4\}\). Since
	\([\Lambda:L_i]=2|x_i|\), we obtain
	\(2|x_i|\in\{1,2,3,4\}\).
	
	We now distinguish the cases \(\bm x\in\Lambda'\) and
	\(\bm x\notin\Lambda'\).
	
	\emph{Case 1: \(\bm x\in\Lambda'\).}
	Here \(x_i\in\{0,\pm1,\pm2\}\) for every \(i\).
	We may assume that \(|x_1|=2\).
	Then	\(L_1=\mathbb Z\bm x+\sum_{i=2}^6\mathbb Z\bm e_i\) and \([\Lambda:L_1]=4\). The vector \(\bm h\) in \eqref{eq:s6-lattice} can be written as
	\[
	\bm h=\frac12\sum_{i=1}^6\bm e_i
	=\frac{1}{2x_1}\bm x+\frac12\sum_{i=2}^6
	\left(1-\frac{x_i}{x_1}\right)\bm e_i.
	\]
	The coefficient of \(\bm x\) is \(\pm\frac{1}{4}\), so
	\(\bm h+L_1\) has order four in \(\Lambda/L_1\).
	Thus \(\Lambda/L_1\) is cyclic of order four, contradicting
	Lemma \ref{lem:no-cyclic-four}.
	Then
	\(x_i\in\{0,\pm1\}\) for every \(i\).
	
	Put \(I=\{i:x_i\ne0\}\) and let
	\(\bm s=(s_1,\ldots,s_6)\in\{-1,1\}^6\).
	Fixing \(s_i=x_i\) for \(i\in I\) and averaging over all choices
	\(s_i\in\{\pm1\}\) for \(i\notin I\), we obtain
	\[
	\begin{aligned}
		v
		&\le \frac{1}{4\cdot 2^{6-|I|}}
		\sum_{\substack{
				\bm s\in\{-1,1\}^6\\
				s_i=x_i\ (i\in I)
		}}
		\left\lVert \sum_{i=1}^6s_i\bm e_i\right\rVert^2\\
		&=\frac{1}{4\cdot 2^{6-|I|}}
		\sum_{\substack{
				\bm s\in\{-1,1\}^6\\
				s_i=x_i\ (i\in I)
		}}
		\left(
		\lVert \bm x\rVert^2
		+\sum_{i\notin I}\lVert \bm e_i\rVert^2
		\right)\\
		&=\frac{7-|I|}{4}.
	\end{aligned}
	\]
	Since \(v>1\) and \(|I| \ge 2\), it follows that \(|I|=2\).
	Writing \(I=\{i,j\}\), we have
	\(1=\lVert \bm x\rVert^2=2+2x_ix_j\langle \bm e_i,\bm e_j\rangle\),
	and hence \(|\langle \bm e_i,\bm e_j\rangle|=\frac{1}{2}\), as required.
	
	\emph{Case 2: \(\bm x\notin\Lambda'\).}
	Here
	\(|x_i|\in\{\frac12,\frac32\}\) for every \(i\).
	If \(|x_i|=\frac12\) for every \(i\), then
	\(v\le\lVert\bm x\rVert^2=1\), a contradiction.
	We may  assume \(x_1=\frac32\) and
	\(x_i\in\{\frac12,\frac32\}\) for \(2\le i\le6\).
	Then \(L_1=\mathbb Z\bm x+\sum_{i=2}^6\mathbb Z\bm e_i\) and
	\([\Lambda:L_1]=3\).
	
	Put \(J=\left\{i\in\{2,\ldots,6\}\,\middle|\,x_i=\frac12\right\}\). Then
	\[
	\bm z
	=
	\frac13\left(\bm x+\sum_{i\in J}\bm e_i\right)
	=
	\bm x-\bm e_1
	-\sum_{\substack{2\le i\le6\\x_i=\frac32}}\bm e_i
	\in\Lambda
	.
	\]
	Applying Lemma~\ref{lem:watson}~(i) with \(m=3\) to the
	successive-minimum frame
	\((\bm x,\bm e_2,\ldots,\bm e_6)\), we obtain
	\(6\le1+|J|\), hence \(|J|=5\).
	Thus \(J=\{2,\ldots,6\}\),
	\(x_2=\cdots=x_6=\frac12\), and
	\(\bm z=\bm x-\bm e_1\).
	By Lemma~\ref{lem:watson}~(ii), we have
	\[
	1
	=
	\lVert\bm z-\bm e_2\rVert^2
	=
	\left\lVert
	\frac{\bm e_1-\bm e_2+\bm e_3+\cdots+\bm e_6}{2}
	\right\rVert^2
	\ge v,
	\]
	contradicting \(v>1\). Thus Case 2 is impossible.
\end{proof}

For the lattice \(\Lambda\) in \eqref{eq:s6-lattice}, normalize
\(\lambda_1(\Lambda)^2=1\), and let \(G\) be the Gram matrix of \(E\).
For \(t\ge0\), define
\[
G_t=I_6+t(G-I_6),
\qquad
Q_t(\bm u)=\bm u^{\mathsf T}G_t\bm u,
\]
where \(\bm u\in L\setminus\{\bm0\}\). Then \(G_0=I_6\) and \(G_1=G\).

Put
\begin{equation}
	\label{eq:L}
	L=\mathbb Z^6+\frac12\mathbb Z\bm1_6
	\quad
	\text{and}
	\quad
	\Lambda(t)=G_t^{\frac{1}{2}}L
	=\{G_t^{\frac{1}{2}}\bm u:\bm u\in L\},
\end{equation}
whenever \(G_t\succ0\).
In particular, \(\Lambda(0)=L\), and \(\Lambda(1)\) is isometric to \(\Lambda\).
For \(\bm u\in L\setminus\{\bm0\}\),
\(Q_t(\bm u)=\bm u^{\mathsf T}G_t\bm u
=\lVert G_t^{\frac{1}{2}}\bm u\rVert^2\)
is the squared norm of \(G_t^{\frac{1}{2}}\bm u\in\Lambda(t)\).

Let \(\bm\epsilon_1,\ldots,\bm\epsilon_6\) denote the standard
orthonormal basis of \(\mathbb R^6\).
Then 
\((\bm\epsilon_1,\ldots,\bm\epsilon_6)\) is a successive-minimum
frame of \(L\).
Put
\(E'_t=(\bm b_1,\ldots,\bm b_6)\), where
\(\bm b_i=G_t^{\frac{1}{2}}\bm\epsilon_i\) for \(1\le i\le6\),
for each \(t\) such that \(G_t\succ0\).
If \(G_t\succ0\), the vectors of \(E'_t\) are linearly
independent since \(G_t^{\frac{1}{2}}\) is invertible, and
\[
\lVert\bm b_i\rVert^2
=\bm\epsilon_i^{\mathsf T}G_t\bm\epsilon_i
=(G_t)_{ii}=1
\qquad(1\le i\le6).
\]
Moreover, we have
\[
\langle\bm b_i,\bm b_j\rangle
=\langle G_t^{\frac{1}{2}}\bm\epsilon_i,G_t^{\frac{1}{2}}\bm\epsilon_j\rangle
=\bm\epsilon_i^{\mathsf T}G_t\bm\epsilon_j
=(G_t)_{ij}
\qquad(1\le i,j\le6),
\]
which implies that \(G_t\) is the Gram matrix of \(E'_t\).
If, in addition, \(Q_t(\bm u)\ge1\) for every
\(\bm u\in L\setminus\{\bm0\}\), then
\(\lambda_1(\Lambda(t))=\cdots=\lambda_6(\Lambda(t))=1\).
In this case, \(E'_t\) is a successive-minimum frame of \(\Lambda(t)\).

\begin{proposition}
	\label{prop:k6}
	For the lattice \(\Lambda\) in \eqref{eq:s6-lattice}, normalize
	\(\lambda_1(\Lambda)=1\). Put
	\(v=\min_{\bm s\in\{-1,1\}^6}\bm s^{\mathsf T}G\bm s/4\).
	With the above notation, we have
	\begin{equation}
		\label{eq:k6}
		\frac{\det G}{4v}\ge\frac3{64}.
	\end{equation}
\end{proposition}

\begin{proof}
	If \(G=I_6\), then \(v=\frac{3}{2}\) and
	\(\det G/(4v)=\frac{1}{6}>\frac{3}{64}\).
	Assume henceforth that \(G\ne I_6\).

	To deform the Gram matrix to an endpoint, set
	\[
	\mathcal T=\left\{t\ge0:G_t\succ0,\quad
	Q_t(\bm u)\ge1\ \text{for all }\bm u\in L\setminus\{\bm0\}\right\},
	\qquad T=\sup\mathcal T.
	\]
	Then we have \(0,1\in\mathcal T\).
	For any \(t_1,t_2\in\mathcal T\) and \(0\le\theta\le1\), put
	\(t=(1-\theta)t_1+\theta t_2\). Since
	\(G_t=(1-\theta)G_{t_1}+\theta G_{t_2}\) and
	\(Q_t(\bm u)=(1-\theta)Q_{t_1}(\bm u)+\theta Q_{t_2}(\bm u)\),
	we have \(G_t\succ0\) and \(Q_t(\bm u)\ge1\) for every
	\(\bm u\in L\setminus\{\bm0\}\).
	Thus \(t\in\mathcal T\), which shows that \(\mathcal T\) is an interval.
	Since \(0\in\mathcal T\) and \(T=\sup\mathcal T\), we obtain
	\([0,T)\subseteq\mathcal T\).
	
	For \(t\in\mathcal T\), the successive-minimum frame \(E'_t\) of
	\(\Lambda(t)\) has Gram matrix \(G_t\).
	Since \([L:\mathbb Z^6]=2\), we have
	\([\Lambda(t):G_t^{1/2}\mathbb Z^6]=2\), where \(L\) is defined in \eqref{eq:L}. Hence
	\(\det(\Lambda(t))^2=\det G_t/4\).
	By \eqref{eq:pair},
	\(|tG_{ij}|=|(G_t)_{ij}|\le1/2\) for \(i\ne j\), which yields
	\(t\le1/(2\max_{i<j}|G_{ij}|)\).
	Moreover, by \eqref{eq:index},
	\(\det G_t=4/M(\Lambda(t))\ge3/16\).
	Since \(G\ne I_6\), we have \(\max_{i<j}|G_{ij}|>0\), and thus
	\[
	1\le T\le\frac{1}{2\max_{i<j}|G_{ij}|}<\infty.
	\]
	Passing to the limit \(t\uparrow T\), we obtain
	\(G_T\succeq0\), \(\det G_T\ge3/16\), and
	\(Q_T(\bm u)\ge1\) for every nonzero \(\bm u\in L\).
	Hence \(G_T\succ0\) and \(T\in\mathcal T\).
	
	For \(t\ge0\), put
	\begin{equation}
		\label{eq:vt}
		v_t=\min_{\bm s\in\{-1,1\}^6}Q_t(\bm s)/4.
	\end{equation}
	
	Thus \(v_0=3/2\) and \(v_1=v\). Whenever \(G_t\succ0\), \(v_t\) is the minimum squared norm among
	\(\frac12G_t^{1/2}\bm s\in\Lambda(t)\), \(\bm s\in\{-1,1\}^6\).
	
	Choose \(\bm s_0\in\{-1,1\}^6\) such that
	\(v=\bm s_0^{\mathsf T}G\bm s_0/4\).
	Since \(\bm s^{\mathsf T}\bm s=6\) for every
	\(\bm s\in\{-1,1\}^6\), \(\bm s_0\) also minimizes
	\(Q_t(\bm u)\) on \(\{-1,1\}^6\) for every \(t\ge0\). Hence
	\[
	v_t=\frac14Q_t(\bm s_0)
	\quad(t\ge0).
	\]
	Since \(\bm s/2\in L\setminus\{\bm0\}\) for every
	\(\bm s\in\{-1,1\}^6\), we have
	\(Q_t(\bm s)/4=Q_t(\bm s/2)\ge1\) for \(0\le t\le T\).
	Hence \(v_t\ge1\).
	
	We next prove
	\begin{equation}
		\label{eq:k6-endpoint}
		\frac{\det G_T}{4v_T}\ge\frac3{64}.
	\end{equation}
	If \(v_T=1\), this follows immediately from
	\(\det G_T\ge\frac{3}{16}\). We may therefore assume \(v_T>1\);
	in this case, we first show that \(\Lambda(T)\) contains a shortest
	vector other than \(\pm\bm b_1,\ldots,\pm\bm b_6\).
	Since \(G_T\succ0\), there exist \(\delta>0\) and \(c>0\)
	such that \(Q_t(\bm u)\ge c\lVert \bm u\rVert^2\) whenever
	\(|t-T|<\delta\). Consequently, the set
	\[
	\mathcal K=\left\{\bm u\in L\setminus\{\bm0\}:
	Q_t(\bm u)\le2\ \text{for some }|t-T|<\delta\right\}
	\]
	is finite. If the only vectors satisfying \(Q_T(\bm u)=1\) were
	\(\pm\bm\epsilon_1,\ldots,\pm\bm\epsilon_6\), then
	\(Q_T(\bm u)>1\) would hold for every
	\(\bm u\in\mathcal K\setminus\{\pm\bm\epsilon_1,\ldots,\pm\bm\epsilon_6\}\).
	Since \(\mathcal K\) is finite and each \(Q_t(\bm u)\) is continuous in \(t\),
	there would exist \(\varepsilon>0\) such that
	\(Q_{T+\varepsilon}(\bm u)\ge1\) for every nonzero \(\bm u\in L\),
	with \(G_{T+\varepsilon}\succ0\).
	Thus \(T+\varepsilon\in\mathcal T\), contradicting
	\(T=\sup\mathcal T\). Hence \(\Lambda(T)\) contains a shortest vector
	distinct from \(\pm\bm b_1,\ldots,\pm\bm b_6\).
	
	We now take \(t=T\), so that
	\(E'_T=(\bm b_1,\ldots,\bm b_6)\).
	By Lemma~\ref{lem:k6-extra-shortest},
	\(|\langle \bm b_i,\bm b_j\rangle|=\frac{1}{2}\) for some \(1\le i<j\le6\).
	We may assume
	\(\langle \bm b_1,\bm b_2\rangle=\frac{1}{2}\), so that
	\(\lVert \bm b_1-\bm b_2\rVert^2=1\). Thus the frame
	\(F=(\bm b_1-\bm b_2,\bm b_2,\bm b_3,\ldots,\bm b_6)\)
	consists of unit shortest vectors, generates the same sublattice
	as \(E'_T\), and has Gram determinant \(\det G_T\). Moreover,
	\[
	\frac{\bm b_1+\cdots+\bm b_6}{2}
	=\bm b_2+\frac{(\bm b_1-\bm b_2)+\bm b_3+\cdots+\bm b_6}{2}.
	\]
	The unique nonzero coset of
	\(\Lambda(T)/\Lambda_F\) is represented by
	\(\frac12((\bm b_1-\bm b_2)+\bm b_3+\cdots+\bm b_6)\).
	Hence its support relative to \(F\) is
	\(S_F=\{1,3,4,5,6\}\).
	
	Since all vectors of \(F\) have unit length, we may apply
	Proposition~\ref{prop:s5} to choose a replacement vector
	\[
	\bm f
	=\frac12\left(\varepsilon_1(\bm b_1-\bm b_2)
	+\sum_{i=3}^6\varepsilon_i\bm b_i\right)
	=\frac12\left(\varepsilon_1\bm b_1-\varepsilon_1\bm b_2
	+\sum_{i=3}^6\varepsilon_i\bm b_i\right),
	\]
where \(\varepsilon_i\in\{\pm1\}\). This vector satisfies \(4\lVert\bm f\rVert^2/\det G_T\le 64/3\).
	From the second expression for \(\bm f\), 
	we have \(\bm f=\frac12\sum_{i=1}^6s_i\bm b_i\) with \(s_i \in \{-1,1 \}\).
	Hence, by the definition of \(v_T\) in \eqref{eq:vt},
	\(v_T\le\lVert\bm f\rVert^2\). We therefore obtain
	\eqref{eq:k6-endpoint} by combining the two inequalities:
	\[
	\frac{\det G_T}{4v_T}
	\ge\frac{\det G_T}{4\lVert \bm f\rVert^2}
	\ge\frac3{64}.
	\]
	
	It remains to transfer the endpoint estimate back to \(t=1\).
	For \(0\le t\le T\), define
	\[
	\Phi(t):=\log\frac{\det G_t}{4v_t}
	=\log\det G_t-\log(\bm s_0^{\mathsf T}G_t\bm s_0).
	\]
	By Lemma~\ref{lem:concavity}, \(\Phi\) is concave
	on \([0,T]\). Moreover, \(\Phi(0)=\log(\frac{1}{6})\), and by
	\eqref{eq:k6-endpoint}, \(\Phi(T)\ge\log(\frac{3}{64})\).
	Since \(T\ge1\), we have by concavity
	\[
	\begin{aligned}
		\log\frac{\det G}{4v}=\Phi(1)
		&\ge\left(1-\frac1T\right)\Phi(0)+\frac1T\Phi(T)\\
		&\ge\left(1-\frac1T\right)\log\frac16
		+\frac1T\log\frac3{64}\\
		&\ge\log\frac3{64}.
	\end{aligned}
	\]
	Exponentiating, we obtain \eqref{eq:k6}.
\end{proof}

\begin{proposition}
	\label{pro:k6-basis}
	Let \(\Lambda\) be the lattice in \eqref{eq:s6-lattice}.
	Every subtuple \(P\) of at most five vectors of
	\((\bm e_1,\ldots,\bm e_6)\) extends to a basis
	\(B=(\bm b_1,\ldots,\bm b_6)\) of \(\Lambda\) satisfying
	\[
	\frac{\det(\Lambda)}{\prod_{i=1}^6\lVert\bm b_i\rVert}
	\ge\frac{\sqrt3}{8}.
	\]
\end{proposition}

\begin{proof}
	Normalize \(\lambda_1(\Lambda)^2=1\), and choose
	\[
	\bm h_{\bm s}=\frac12\sum_{i=1}^6s_i\bm e_i,
	\qquad
	\lVert \bm h_{\bm s}\rVert^2
	=v=\min_{\bm s\in\{-1,1\}^6}\frac14\bm s^{\mathsf T}G\bm s.
	\]
	Choose \(j\) such that \(\bm e_j\) is outside \(P\), and set
	\(B=(\bm e_1,\ldots,\bm e_{j-1},\bm h_{\bm s},
	\bm e_{j+1},\ldots,\bm e_6)\). Then \(B\) contains \(P\).
	Since \(|\det\nolimits_E(B)|=\frac{1}{2}=[\Lambda:\Lambda']^{-1}\),
	\(B\) is a basis of \(\Lambda\).
	By Proposition~\ref{prop:k6}, we have
	\[
	\frac{\det(\Lambda)}{\prod_{\bm b\in B}\lVert\bm b\rVert}
	=\sqrt{\frac{\det G}{4v}}\ge\frac{\sqrt3}{8}.
	\]
\end{proof}

\subsection{Cases \texorpdfstring{\([\Lambda:\Lambda']=3\) and \([\Lambda:\Lambda']=4\)}{iota=3 and iota=4}}

In this subsection, we consider the two cases
\([\Lambda:\Lambda']=3\) and \([\Lambda:\Lambda']=4\).

Recall that \(\Lambda\subset\mathbb R^6\) is a  lattice,
\(E=(\bm e_1,\ldots,\bm e_6)\) is a successive-minimum frame of
\(\Lambda\), and
\(
\Lambda'=\sum_{i=1}^6\mathbb Z\bm e_i.
\)
For \([\Lambda:\Lambda']=3\), we use Watson's identity to replace
\(\bm e_j\) by \(\bm h-\varepsilon_i\bm e_i\) with \(i\ne j\).
For \([\Lambda:\Lambda']=4\), we replace two frame vectors by
\(\bm h_{\bm c_1}\) and \(\bm h_{\bm c_2}\) from the binary code
in Lemma~\ref{lem:index-four}.
In both cases, we obtain a basis \(B\) of \(\Lambda\)
satisfying
\[
\frac{\det(\Lambda)}
{\prod_{\bm b\in B}\lVert\bm b\rVert}
\ge\frac{\sqrt3}{8}.
\]
\begin{lemma}
	\label{lem:index-three}
	Assume that \([\Lambda:\Lambda']=3\). Then there exist
	\(\varepsilon_i\in\{\pm1\}\) such that
	\[
	\Lambda=\Lambda'+\mathbb Z\bm h,
	\quad
	\bm h=\frac13\sum_{i=1}^6\varepsilon_i\bm e_i.
	\]
	Moreover, all \(\bm e_i\) and
	\(\bm h-\varepsilon_i\bm e_i\), \(1\le i\le6\),
	are shortest vectors of \(\Lambda\).
\end{lemma}

\begin{proof}
	Choose a generator \(\bm h+\Lambda'\) of \(\Lambda/\Lambda'\).
	Since \(3\bm h\in\Lambda'\), we may write
	\(\bm h=\frac13\sum_{i=1}^6a_i\bm e_i\) with \(a_i\in\mathbb Z\).
	Replacing \(\bm h\) by another representative of the same coset and
	reducing the coefficients modulo \(3\), we may assume
	\[
	\bm h=\frac13\sum_{i\in S}\varepsilon_i\bm e_i,
	\quad
	\varepsilon_i\in\{\pm1\},
	\]
	where \(S\ne\varnothing\).
	
	Replacing \(\bm e_i\) by \(\varepsilon_i\bm e_i\) for \(i\in S\)
	in \(E\) yields another successive-minimum frame.
	Applying Lemma~\ref{lem:watson}~(i) with \(m=3\) to this frame,
	we obtain \(|S|\ge6\). Since \(S\subseteq\{1,\ldots,6\}\),
	we have \(S=\{1,\ldots,6\}\) and \(|S|=2m\).
	By Lemma~\ref{lem:watson}~(ii), we conclude that
	\[
	\lVert \bm e_i\rVert^2
	=
	\lVert \bm h-\varepsilon_i\bm e_i\rVert^2
	=
	\lambda_1(\Lambda)^2
	\quad(1\le i\le6).
	\]
\end{proof}

\begin{lemma}
	\label{lem:index-four}
	Assume that \([\Lambda:\Lambda']=4\). Then
	\(\Lambda/\Lambda'\cong(\mathbb Z/2\mathbb Z)^2\) and the binary code
	\[
	\mathcal C
	=
	\left\{
	\bm c=(c_1,\ldots,c_6)\in\mathbb F_2^6:
	\bm h_{\bm c}=\frac12\sum_{i=1}^6c_i\bm e_i\in\Lambda
	\right\}
	\]
	has dimension \(2\) over \(\mathbb F_2\). Every nonzero codeword has weight four. Moreover, all frame
	vectors and all \(\bm h_{\bm c}\) with
	\(\bm c\in\mathcal C\setminus\{\bm0\}\) are shortest vectors
	of \(\Lambda\).
\end{lemma}

\begin{proof}
	By Lemma	\ref{lem:no-cyclic-four}, \(\Lambda/\Lambda'\) is not cyclic, which implies
	\(\Lambda/\Lambda'\cong(\mathbb Z/2\mathbb Z)^2\). Then \[
	\Lambda/\Lambda'
	=
	\left\{
	\Lambda',
	\bm h_1+\Lambda',
	\bm h_2+\Lambda',
	\bm h_1+\bm h_2+\Lambda'
	\right\},
	\]
	where \(2\bm h_1,2\bm h_2\in\Lambda'\). 
	By \eqref{eq:index-two-coset}, the map \(\bm c\mapsto\bm h_{\bm c}+\Lambda'\) gives an isomorphism
	\(\mathcal C\cong\Lambda/\Lambda'\). Hence
	\(|\mathcal C|=4\) and therefore \(\dim\mathcal C=2\).
	
	Let \(\bm c_1,\bm c_2,\bm c_3\) be the three nonzero codewords of
	\(\mathcal C\), with \(\bm c_3=\bm c_1+\bm c_2\).
	By Lemma~\ref{lem:watson}~(i),
	\(\operatorname{wt}(\bm c_k)\ge4\) for \(1\le k\le3\).
	For each coordinate \(j\),
	\[
	\bigl((\bm c_1)_j,(\bm c_2)_j,(\bm c_3)_j\bigr)
	\in
	\{(0,0,0),(1,0,1),(0,1,1),(1,1,0)\}.
	\]
	Thus each coordinate contributes either \(0\) or \(2\) to
	\(\sum_{k=1}^3\operatorname{wt}(\bm c_k)\) and hence
	\[
	3\cdot4
	\le
	\sum_{k=1}^3\operatorname{wt}(\bm c_k)
	=
	\sum_{j=1}^6\sum_{k=1}^3(\bm c_k)_j
	\le
	2\cdot6
	=
	12.
	\]
	Therefore \(\operatorname{wt}(\bm c_k)=4\) for \(1\le k\le3\).
	
	Put \(S_k=\operatorname{supp}(\bm c_k)\). Since
	\(\bm c_3=\bm c_1+\bm c_2\), we have
	\[
	|S_1|=|S_2|=|S_3|=4,
	\quad
	|S_1\cap S_2|=2,
	\quad
	S_1\cup S_2=\{1,\ldots,6\}.
	\]
	Since \(E\) is a successive-minimum
	frame of \(\Lambda\), \(E\) is also a successive-minimum frame of
	\(\Lambda'+\mathbb Z\bm h_{\bm c_k}\) for each \(k\). Moreover, 
	\([\Lambda'+\mathbb Z\bm h_{\bm c_k}:\Lambda']=2\), \(|S_k|=4\).
	Applying
	Lemma~\ref{lem:index-two-support-four}, we have
	\[
	\lVert \bm e_i\rVert=\lVert \bm h_{\bm c_k}\rVert
	\qquad (i\in S_k).
	\]
	Since \(S_1\cap S_2\ne\varnothing\) and
	\(S_1\cup S_2=\{1,\ldots,6\}\), all six frame vectors
	have the same length. Hence, we obtain
	\[
	\lVert \bm e_i\rVert
	=\lVert \bm h_{\bm c_k}\rVert
	=\lambda_1(\Lambda)
	\qquad (1\le i\le6,\ 1\le k\le3).
	\]
\end{proof}

\begin{proposition}
	\label{prop:index-three-four-bound}
	Assume \([\Lambda:\Lambda']\in\{3,4\}\). Every primitive subtuple
	\(P\) of at most five shortest vectors from \(E\) extends to a
	basis \(B=(\bm b_1,\ldots,\bm b_6)\) of \(\Lambda\) satisfying
	\[
	\frac{\det(\Lambda)}{\prod_{i=1}^6\lVert\bm b_i\rVert}
	\ge\frac{\sqrt3}{8}.
	\]
\end{proposition}

\begin{proof}
	Let \(J=\{j:\bm e_j\notin P\}\). If
	\([\Lambda:\Lambda']=3\), choose \(j\in J\) and \(i\ne j\).
	With \(\bm h\) and \(\varepsilon_i\) as in
	Lemma~\ref{lem:index-three}, set
	\[
	B=(\bm e_1,\ldots,\bm e_{j-1},
	\bm h-\varepsilon_i\bm e_i,
	\bm e_{j+1},\ldots,\bm e_6).
	\]
	By Lemma~\ref{lem:index-three}, every vector in \(B\) is shortest.
	Since \(|\det\nolimits_E(B)|=\frac{1}{3}=[\Lambda:\Lambda']^{-1}\), \(B\) is a basis of \(\Lambda\) containing \(P\).
	
	If \([\Lambda:\Lambda']=4\), let \(\mathcal C\) be as in
	Lemma~\ref{lem:index-four}. Let
	\(\rho:\mathcal C\to\mathbb F_2^J\) be given by
	\(\bm c\mapsto(c_j)_{j\in J}\).
	If \(\bm0\ne\bm c\in\ker\rho\), then
	\(\operatorname{supp}(\bm c)\subseteq\{1,\ldots,6\}\setminus J\), and hence
	\[
	\bm h_{\bm c}
	=\frac12\sum_{i\notin J}c_i\bm e_i
	\in
	\Lambda\cap\operatorname{span}_{\mathbb R}P
	\setminus
	\sum_{i\notin J}\mathbb Z\bm e_i,
	\]
	contradicting the primitivity of \(P\). Thus \(\rho\) is injective. Since \(\dim\mathcal C=2\), choose
	\(j_1<j_2\) in \(J\) and a basis
	\(\bm c_1,\bm c_2\) of \(\mathcal C\) such that
	\((\bm c_1)_{j_1}=(\bm c_2)_{j_2}=1\) and
	\((\bm c_1)_{j_2}=(\bm c_2)_{j_1}=0\).
	Set \[B=(\bm e_1,\ldots,\bm e_{j_1-1},\bm h_{\bm c_1},
	\bm e_{j_1+1},\ldots,\bm e_{j_2-1},\bm h_{\bm c_2},
	\bm e_{j_2+1},\ldots,\bm e_6).\] Then
	\(|\det\nolimits_E(B)|=\frac{1}{4}=[\Lambda:\Lambda']^{-1}\), so \(B\) is a basis containing \(P\).
	Its vectors are shortest by Lemma~\ref{lem:index-four}.
	
	In either case, \(\prod_{\bm b\in B}\lVert\bm b\rVert^2
	=\prod_{i=1}^6\lVert\bm e_i\rVert^2\), and by
	\eqref{eq:index} we obtain
	\[
	\frac{\det(\Lambda)}{\prod_{\bm b\in B}\lVert\bm b\rVert}
	=\frac{1}{\sqrt{M(\Lambda)}}\ge\frac{\sqrt3}{8}.
	\]
\end{proof}

\subsection{Extension of Primitive Shortest-Vector Tuples}
\label{subsecbuchong}

In this subsection, we treat the two remaining cases with
\([\Lambda:\Lambda']=2\). For \(|S|=5\), let \(j\) be the unique
index outside \(S\). The remaining case is
\(\max_{i\in S}\lVert\bm e_i\rVert^2>\lVert\bm e_j\rVert^2\).
For \(|S|=6\), it remains to consider the case where the six frame
vectors do not all have the same length.

Put
\begin{equation}
	\label{eq:V}
	V=\operatorname{span}_{\mathbb R}\{\bm x\in\Lambda:
	\lVert\bm x\rVert=\lambda_1(\Lambda)\},
	\qquad r=\dim V.
\end{equation}
By contracting \(V^\perp\) and applying descending induction on \(r\),
we show that every primitive tuple of at most five shortest vectors
extends to a basis \(B\) of \(\Lambda\) satisfying
\[
\frac{\det(\Lambda)}{\prod_{\bm b\in B}\lVert\bm b\rVert}
\ge \frac{\sqrt3}{8}.
\]

\begin{theorem}
	\label{prop:extension}
	Let \(P=(\bm e_1,\ldots,\bm e_k)\) be a primitive tuple of shortest
	vectors of a lattice \(\Lambda\subset\mathbb R^6\), where
	\(0\le k\le5\); for \(k=0\), no vectors are prescribed.
	Then \(P\) extends to a basis \(B=(\bm b_1,\ldots,\bm b_6)\)
	satisfying
	\[
	\frac{\det(\Lambda)}{\prod_{i=1}^6\lVert\bm b_i\rVert}
	\ge\frac{\sqrt3}{8}.
	\]
\end{theorem}

\begin{proof}
We may assume \(\lambda_1(\Lambda)=1\).
Extend \(P\) to a successive-minimum frame
\(E=(\bm e_1,\ldots,\bm e_6)\) such that
\(V=\operatorname{span}_{\mathbb R}(\bm e_1,\ldots,\bm e_r)\),
and put \(\Lambda'=\sum_{i=1}^6\mathbb Z\bm e_i\), where \(V\) is defined in \eqref{eq:V}.

We proceed by descending induction on \(r\), for all lattices and
admissible tuples \(P\). If \(r=6\), all \(e_i\) are shortest,
and the assertion follows from \eqref{eq:index1t4} and
Propositions~\ref{prop:index-two-support-four-bound},
\ref{prop:s5}, \ref{pro:k6-basis}, and
\ref{prop:index-three-four-bound}.

Assume \(r<6\). The preceding results settle all cases except possibly
those with \([\Lambda:\Lambda']=2\) and
\(S\nsubseteq\{1,\ldots,r\}\).
Indeed, if \(S\subseteq\{1,\ldots,r\}\), then
Lemma~\ref{lem:watson}~(i) gives
\(4\le |S|\le r<6\).
Since \(\|\bm e_i\|=1\) for all \(i\in S\),
Proposition~\ref{prop:index-two-support-four-bound}
or~\ref{prop:s5} applies.
It remains to consider the case where \([\Lambda:\Lambda']=2\) and
\(S\cap\{r+1,\ldots,6\}\ne\varnothing\).
By \eqref{eq:index-two-coset},
\(\Lambda\setminus\Lambda'=\bm h+\Lambda'\), where \(\bm h\) is defined in \eqref{eq:index-two-coset}.
Hence \((\Lambda\setminus\Lambda')\cap V=\varnothing\), which implies
\[
\Lambda\cap V=\Lambda'\cap V
=\sum_{i=1}^r\mathbb Z\bm e_i.
\]
Thus, \((\bm e_1,\ldots,\bm e_r)\) is primitive.

For \(0<t\le1\), put \(T_t=I_V\oplus tI_{V^\perp}\) and
\(m(t)=\min_{\bm x\in\Lambda\setminus V}\lVert T_t\bm x\rVert\).
By the definition of \(V\) in \eqref{eq:V}, we have \(m(1)>1\). Since \(T_t\) fixes \(V\),
\eqref{eq:Mlamu} gives
\[
\min\{1,m(t)\}^2
=\lambda_1(T_t\Lambda)^2
\le \gamma_6\det(T_t\Lambda)^{1/3}
=\gamma_6 t^{(6-r)/3}\det(\Lambda)^{1/3}
\longrightarrow 0
\qquad(t\to0).
\]

Fix any \(a\in(0,1)\). For \(a\le t\le1\), we have
\(m(t)\le m(1)\) and
\(\lVert T_t\bm x\rVert\ge a\lVert\bm x\rVert\).
Thus every vector attaining \(m(t)\) belongs to the finite set
\(\{\bm x\in\Lambda\setminus V:\lVert\bm x\rVert\le m(1)/a\}\).
Since \(m(t)\) is the minimum of finitely many continuous
functions on \([a,1]\), and \(a\) is arbitrary,
\(m\) is continuous on \((0,1]\).
Hence, by the intermediate value theorem,
\(m(t_0)=1\) for some \(t_0\in(0,1)\).

Write \(T=T_{t_0}\). Then \(\lambda_1(T\Lambda)=1\), and the shortest
vectors of \(T\Lambda\) include \(\bm e_1,\ldots,\bm e_r\) and a vector
outside \(V\). Their span therefore has dimension greater than \(r\).
Moreover,
\(T\Lambda\cap V=\Lambda\cap V=\sum_{i=1}^r\mathbb Z\bm e_i\),
which implies that \((\bm e_1,\ldots,\bm e_r)\) is primitive in
\(T\Lambda\). Since the shortest vectors of \(T\Lambda\) span a space
of dimension greater than \(r\), and \(r\le5\),
the descending induction hypothesis gives a basis
\(B'=(\bm b'_1,\ldots,\bm b'_6)\) of \(T\Lambda\)
such that
\[
\frac{\det(T\Lambda)}
{\prod_{i=1}^6\lVert\bm b'_i\rVert}
\ge\frac{\sqrt3}{8},
\]
where \(\bm b'_i=\bm e_i\) for \(1\le i\le r\).
Applying \(T^{-1}=I_V\oplus t_0^{-1}I_{V^\perp}\) to \(B'\), we obtain a basis \(B=(\bm b_1,\ldots,\bm b_6)\) of
\(\Lambda\) containing \(P\), with \(\bm b_i=\bm e_i\) for \(i\le r\).

For \(i\le r\), we have \(T\bm b_i=\bm b_i\), and for \(i>r\),
\(\lVert T\bm b_i\rVert\ge t_0\lVert\bm b_i\rVert\). Using
\(\det(T\Lambda)=t_0^{6-r}\det(\Lambda)\), we obtain
\[
\frac{\det(\Lambda)}{\prod_{i=1}^6\lVert\bm b_i\rVert}
\ge
\frac{\det(T\Lambda)}{\prod_{i=1}^6\lVert T\bm b_i\rVert}
=\frac{\det(T\Lambda)}
{\prod_{i=1}^6\lVert\bm b'_i\rVert}
\ge \frac{\sqrt{3}}{8}.
\]
This completes the induction.
\end{proof}

\section{Determination of \(\beta_6\)}
\label{sec:proof}
In this section, we prove that \(\beta_6=\frac{\sqrt3}{8}\).
Taking \(k=0\) in Theorem~\ref{prop:extension}, we obtain the lower bound
\(\beta_6\ge\frac{\sqrt3}{8}\). To prove the reverse inequality,
we use the minimum length and covolume of the root lattice \(E_6\)
defined as follows:
\begin{equation}
\label{eq:e6-coordinates}
E_6=\left\{
\left(z_1+\frac m2,\ldots,z_5+\frac m2,\frac{\sqrt3\,m}{2}\right):
z_1,\ldots,z_5,m\in\mathbb Z,\quad
\sum_{i=1}^5z_i\in2\mathbb Z
\right\}.
\end{equation}

\begin{lemma}
	\label{lem:e6-upper-bound}
Let \(\beta_n\) be defined by \eqref{eq:beta}. Then
	\[
	\beta_6\le\frac{\sqrt3}{8}.
	\]
\end{lemma}

\begin{proof}
The lattice \(E_6\) satisfies
\(\lambda_1(E_6)^2=2\) and \(\det(E_6)^2=3\)
~\cite[Table~V, p.~482]{ConwaySloane1983}.
	Hence every basis \(B\) of \(E_6\) satisfies
	\[
	\frac{\det(E_6)}
	{\prod_{\bm b\in B}\lVert\bm b\rVert}
	\le
	\frac{\sqrt3}{(\sqrt2)^6}
	=
	\frac{\sqrt3}{8}.
	\]
Suppose
\(\beta_6>\frac{\sqrt3}{8}\).
By the definition of \(\beta_6\), applied to the lattice \(E_6\),
there would exist a basis \(B\) of \(E_6\) such that
\[
\frac{\det(E_6)}
{\prod_{\bm b\in B}\lVert\bm b\rVert}
\ge \beta_6
>
\frac{\sqrt3}{8}.
\]
A contradiction. Hence
\(
\beta_6\le\frac{\sqrt3}{8}.
\)
\end{proof}

\begin{theorem}
	\label{thm:main}
	Let \(\beta_n\) be defined by \eqref{eq:beta}. Then
	\[
	\beta_6=\frac{\sqrt3}{8}.
	\]
	The bound is attained by the root lattice \(E_6\) defined in
	\eqref{eq:e6-coordinates}.
\end{theorem}

\begin{proof}
	Taking \(k=0\) in Theorem~\ref{prop:extension} and using
	\eqref{eq:beta}, we obtain \(\beta_6\ge\frac{\sqrt3}{8}\).
	Lemma~\ref{lem:e6-upper-bound} gives the reverse inequality. Applying Theorem~\ref{prop:extension} to \(E_6\) with \(k=0\) shows that equality is attained.
\end{proof}

\begin{remark}
The root lattice \(E_8\) is defined as
\[
E_8=\left\{
(x_1,\ldots,x_8)\in\mathbb Z^8\cup
\left(\mathbb Z+\tfrac12\right)^8:
\sum_{i=1}^8 x_i\in 2\mathbb Z
\right\}.
\]
The map
\((x_1,\ldots,x_5,t,t,t)\mapsto(x_1,\ldots,x_5,\sqrt3\,t)\)
is an isometry from \(E_8\cap\{x_6=x_7=x_8\}\) onto the lattice \(E_6\) in \eqref{eq:e6-coordinates}.
The geometry of \(E_8\) also yields codes with optimal minimum toroidal distance
for lattice-based encryption~\cite{LiuSakzad2026,ZhongLuoSong2026}.
By Theorem~\ref{thm:main}, every six-dimensional lattice \(\Lambda\) admits
a basis \(B\) satisfying
\(\det(\Lambda)/\prod_{\bm b\in B}\lVert\bm b\rVert\ge\beta_6=\sqrt3/8\).
This sharp lower bound may serve as a benchmark for basis reduction
on six-dimensional blocks in lattice cryptography.
\end{remark}

\end{document}